\documentclass[11pt,reqno]{amsart}
\usepackage[T1]{fontenc}
\usepackage{lmodern}
\usepackage[a4paper,margin=30mm]{geometry}
\usepackage{amsmath,amssymb,amsthm,mathtools}
\usepackage[expansion=false]{microtype}
\usepackage{enumitem}
\usepackage[hidelinks,bookmarksnumbered]{hyperref}

\newcommand{\N}{\mathbb N}
\newcommand{\F}{\mathcal F}
\newcommand{\D}{\mathsf D}
\newcommand{\E}{\mathsf E}
\newcommand{\va}[2]{\mathrm v_{#1}(#2)}
\newcommand{\height}[1]{\mathrm h(#1)}
\DeclareMathOperator{\ord}{ord}
\DeclareMathOperator{\supp}{supp}
\DeclareMathOperator{\Stab}{Stab}
\DeclarePairedDelimiter{\floor}{\lfloor}{\rfloor}
\DeclarePairedDelimiter{\ceil}{\lceil}{\rceil}

\theoremstyle{plain}
\newtheorem{conjecture}{Conjecture}[section]
\newtheorem{definition}{Definition}[section]
\newtheorem{theorem}{Theorem}[section]
\newtheorem{lemma}[theorem]{Lemma}

\newtheorem{corollary}[theorem]{Corollary}
\numberwithin{equation}{section}

\allowdisplaybreaks[2]
\setlist[enumerate]{label=\textup{(\arabic*)},leftmargin=2.2em,itemsep=2pt,topsep=4pt}

\hypersetup{
pdftitle={On zero-sum subsequences of length not divisible by a given integer},
pdfauthor={Huijuan Qi},
pdfsubject={Exact zero-sum thresholds in cyclic groups},
pdfkeywords={cyclic group, zero-sum subsequence, Davenport constant, Kneser's theorem}
}

\title[Zero-sum subsequences of restricted length]{On zero-sum subsequences of length not divisible by a given integer}
\author[H. Qi]{Huijuan Qi}
\address{Research Center for Mathematics and Interdisciplinary Sciences, Shandong
	University, Qingdao 266237, China, and the Frontiers Science Center for Nonlinear Expectations, Ministry of
	Education, Qingdao 266237, China}
\email{huijaunqi175@163.com}
\date{}

\begin{document}

\begin{abstract}
Let $n\ge3$ and $k\ge2$ be integers with $k\nmid n$.
We denote by $\E_k(C_n)$ the smallest positive integer $\ell$ such that
every sequence $S$ over the cyclic group $C_n$ with $|S|\ge\ell$
contains a nonempty zero-sum subsequence $T$ with $k\nmid |T|$.
We prove that
\[
\E_k(C_n)=\floor*{\frac{k}{k-1}(n-1)}+1.
\]
This settles a conjecture of Gao, Jiang, Li, and Qi for $\gcd(k,n)=1$
and extends the conjectured formula to all $k\ge2$ with $k\nmid n$.
\end{abstract}

\maketitle

\section{Introduction and main results}\label{sec:intro}

For a positive integer $n$, let $C_n$ denote a cyclic group of order $n$.
Throughout this paper, we write finite abelian groups additively and
denote the identity element by $0$. Every nontrivial finite abelian
group $G$ can be written as
\[
G = C_{n_1} \oplus \cdots \oplus C_{n_r}
\]
with $1 < n_1 \mid n_2 \mid \cdots \mid n_r$.
We call $r$ the \emph{rank} of $G$ and $n_r=\exp(G)$ its \emph{exponent}.

A sequence over $G$ is an unordered collection of elements of $G$,
with repetitions allowed. It is a \emph{zero-sum sequence} if its
terms sum to $0$. A basic problem in direct zero-sum theory is to
determine the least length that guarantees a nonempty zero-sum
subsequence with prescribed properties. For background, see the
survey~\cite{GG06} and the monograph~\cite{GHK}.

The Erd\H{o}s--Ginzburg--Ziv constant $\mathsf{s}(G)$ is the least
positive integer $\ell$ such that every sequence over $G$ of length
$\ell$ contains a zero-sum subsequence of length $\exp(G)$.
In 1961, Erd\H{o}s, Ginzburg, and Ziv~\cite{EGZ} proved that
$\mathsf{s}(C_n)=2n-1$. For alternative proofs of the
Erd\H{o}s--Ginzburg--Ziv theorem, see Alon and Dubiner~\cite{AD93}.

The Davenport constant $\D(G)$ is the least positive integer $\ell$
such that every sequence $S$ over $G$ with $|S|\ge\ell$ contains a
nonempty zero-sum subsequence. At the 1966 Midwestern Conference on
Group Theory and Number Theory, H.~Davenport posed the problem of
determining $\D(G)$ in connection with the factorization of principal
ideals~\cite[p.~8]{OlsonI}. If $G$ is the ideal class group of a
number field $K$ with ring of integers $\mathcal O_K$, then $\D(G)$
is the maximum number of prime ideals, counted with multiplicity,
in the factorization of $a\mathcal O_K$ as $a$ ranges over the
irreducible elements of $\mathcal O_K$. The maximum is the same
if only distinct prime ideals are counted~\cite[Section~1]{GG06}.
For early work on zero-sum sequences, see~\cite{MO67,vEK67}.
Alford, Granville, and Pomerance~\cite[Theorem~1.1]{AGP} used an
upper bound for $\D(G)-1$ in their proof that there are infinitely
many Carmichael numbers.

In his study of $\mathsf{s}(G)$, Gao~\cite[p.~66]{Gao01} introduced
the following invariant.
\begin{definition}
Let $G$ be a finite abelian group and let $k\ge2$ be an integer with
$k\nmid\exp(G)$. We denote by $\E_k(G)$ the smallest positive integer
$\ell$ such that every sequence $S$ over $G$ with $|S|\ge\ell$ has
a nonempty zero-sum subsequence $T$ with $k\nmid |T|$.
\end{definition}
Gao~\cite[Theorem~1.3 and Proposition~3.1]{Gao01} proved that
$\E_2(G)=2\D(G)-1$ when $G$ is cyclic of odd order or a $p$-group
for an odd prime $p$. Schmid subsequently determined $\E_k(G)$
for finite abelian $p$-groups when $\gcd(p,k)=1$.
The following lemma collects Schmid's
results~\cite[Theorem~1.2 and Lemmas~2.1, 2.3, and~2.4]{Schmid01}
in the form given in~\cite[Lemma~1.2]{GJLQ}.

\begin{lemma}\label{lem:lower}
Let
$G=C_{n_{1}}\oplus C_{n_{2}}\oplus\ldots\oplus C_{n_{r}}$ with $1<n_1|\ldots| n_r$
and $k$ be a positive integer not dividing $\exp(G)$.

{\rm (1)}
$$\mathrm{D}(G)\leq \mathrm{E}_k(G)\leq \mathrm{s}(G).$$
Specifically, the equality on the left-hand side is valid if
$k>\mathrm{D}(G)$.

{\rm (2)}
$$
\mathrm{E}_{k}(G)\ge \biggl\lfloor\frac{k}{k-1}\sum\limits_{i=1}^{r}(n_{i}-1)\biggl\rfloor+1.
$$
Moreover, equality holds if $G$ is a $p$-group and $\gcd(p,k)=1$.
\end{lemma}
Motivated by the lower bound in Lemma~\ref{lem:lower}(2), Gao, Jiang, Li, and
Qi~\cite[Conjecture~1.3]{GJLQ} proposed the following conjecture.

\begin{conjecture}
Let $n\ge3$ and $k\ge2$ be integers with $\gcd(k,n)=1$. Then
\[
\E_k(C_n)=\floor*{\frac{k}{k-1}(n-1)}+1.
\]
\end{conjecture}
The same authors~\cite[Theorems~1.4 and~1.5]{GJLQ} established this
formula for $k=3$ with $3\nmid n$ and for $\ceil*{n/2}<k<n$.

In this paper, we prove that Schmid's lower bound is sharp for
every cyclic group $C_n$ with $n\ge3$ whenever $k\nmid n$.
In particular, this settles the conjecture. Our proof uses the
divisibility condition on the lengths of zero-sum subsequences
to estimate the sizes of sets of subsequence sums.

\begin{theorem}\label{thm:main}
Let $n\ge3$ and $k\ge2$ be integers with $k\nmid n$. Then
\[
\E_k(C_n)=n+\floor*{\frac{n-1}{k-1}}
=\floor*{\frac{k}{k-1}(n-1)}+1.
\]
\end{theorem}

Other restrictions on the lengths of zero-sum subsequences have
also been studied. Geroldinger, Grynkiewicz, and
Schmid~\cite[Theorem~5.2]{GGS} determined the corresponding constants
for groups of rank at most two when the length is required to be
divisible by a given integer. Gao, Li, Zhao, and
Zhuang~\cite[Theorem~1.3(1)]{GLZZ} considered the case of a single
forbidden length. They proved that if $n\ge3$ and $2\le\ell\le n-1$,
then every sequence over $C_n$ of length $n+1$ contains a nonempty
zero-sum subsequence of length other than~$\ell$.

Section~\ref{sec:prelim} introduces the notation and collects the
preliminary results. In Section~\ref{sec:elementary}, we study
multiplicities and pairs of distinct terms. Section~\ref{sec:complete}
deals with sets of subsequence sums. We complete the proof of
Theorem~\ref{thm:main} in Section~\ref{sec:partition}.

\section{Notation and preliminaries}\label{sec:prelim}

\subsection{Notation}
Let $G$ be a finite abelian group. We denote the set of positive integers
by $\N$ and put $\N_0=\N\cup\{0\}$.
For $a,b\in\N_0$, let $[a,b]=\{x\in\N_0\mid a\le x\le b\}$.
For a prime $p$ and $n\in\N$, let $v_p(n)=\max\{j\in\N_0\mid p^j\mid n\}$.
Let $\mathcal{F}(G)$ denote the free abelian monoid with basis $G$,
written multiplicatively. Its elements are called \emph{sequences}
over $G$, and its identity element $\emptyset$ is the \emph{empty sequence}.
Every sequence $S$ over $G$ can be written in the form
\[
S=g_1 \cdot \ldots \cdot g_{\ell}=\prod_{g \in G} g^{\mathrm{v}_g(S)},
\]
where $\mathrm{v}_g(S)\in\mathbb{N}_0$ denotes the \emph{multiplicity}
of $g$ in $S$. We say that $S$ contains $g$ if $\mathrm{v}_g(S)>0$.

A sequence $T$ is a \emph{subsequence} of $S$, written $T\mid S$,
if $\mathrm{v}_g(T) \leq \mathrm{v}_g(S)$ for all $g \in G$.
If $T\mid S$, then $ST^{-1}$ denotes the sequence obtained by
deleting $T$ from $S$. For sequences $S_1$ and $S_2$ over $G$,
their product $S_1S_2$ is determined by
$\mathrm{v}_g(S_1S_2)=\mathrm{v}_g(S_1)+\mathrm{v}_g(S_2)$
for all $g\in G$. Two subsequences $S_1$ and $S_2$ of $S$ are
\emph{disjoint} if $S_1\mid SS_2^{-1}$. For $g\in G$, we write
$g+S=(g+g_1)\cdot\ldots\cdot(g+g_\ell)$ and
$g-S=(g-g_1)\cdot\ldots\cdot(g-g_\ell)$.

The \emph{length} and the \emph{sum} of $S$ are given by
\[
|S|=\ell=\sum_{g\in G}\mathrm{v}_g(S)\in\mathbb{N}_0,\qquad
\sigma(S)=\sum_{i=1}^{\ell}g_i=\sum_{g\in G}\mathrm{v}_g(S)g\in G,
\]
respectively. We call $\supp(S)=\{g\in G\mid\mathrm{v}_g(S)>0\}\subset G$
the \emph{support} of $S$ and
$\mathrm{h}(S)=\max\{\mathrm{v}_g(S)\mid g\in G\}$
the \emph{maximum multiplicity} in $S$.
We write $\ord(g)$ for the order of $g$ and put $2G=\{2g\mid g\in G\}$.
We call $S$ a \emph{zero-sum sequence} if $\sigma(S)=0\in G$.
We say that $S$ is \emph{zero-sum free} if it has no nonempty
zero-sum subsequence.

Every map $f\colon G\rightarrow G'$ between finite abelian groups
extends uniquely to a monoid homomorphism
$\mathcal{F}(G)\rightarrow\mathcal{F}(G')$, also denoted by $f$.
If $f$ is a group homomorphism, then $\sigma(f(S))=f(\sigma(S))$
for every $S\in\mathcal{F}(G)$.

When selecting subsequences, we distinguish between different
occurrences of the same term. For $j\in[0,\ell]$, let
\[
\Sigma^{(j)}(S)=\{\sigma(T)\colon T\mid S,\ |T|=j\},\qquad
\Sigma_0(S)=\bigcup_{j=0}^{\ell}\Sigma^{(j)}(S).
\]
In particular, $\Sigma^{(0)}(S)=\{0\}$ and
$\Sigma_0(S_1S_2)=\Sigma_0(S_1)+\Sigma_0(S_2)$.
When comparing zero-sum subsequences below, we allow the empty
subsequence, whose length is divisible by every positive integer.

For a nonempty subset $X$ of $G$, let
$\Stab(X)=\{g\in G\mid g+X=X\}$. The set $X$ is called aperiodic
if $\Stab(X)=\{0\}$.

\subsection{Some preliminary results}

We first recall two results of Gao, Jiang, Li, and
Qi~\cite[Theorem~1.5 and Corollary~4.1]{GJLQ}.

\begin{lemma}\label{lem:known}
Let $n\ge2$ and $k\ge3$ be integers with $k\nmid n$. Then
\[
\E_k(C_n)\le\floor*{\frac32(n-1)}+1.
\]
Moreover, if $\lceil n/2\rceil<k<n$, then $\E_k(C_n)=n+1$.
\end{lemma}

The following formula for the Davenport constant is due independently
to Kruyswijk and Olson (see~\cite[Theorem~3.1]{GG06}
and~\cite{OlsonII}). For this formulation,
see~\cite[Eq.~(5.2)]{GGS}.

\begin{lemma}\label{lem:davenport}
Let $m,n$ be positive integers with $m\mid n$. Then
$\D(C_m\oplus C_n)=m+n-1$.
\end{lemma}

The following form of Kneser's addition theorem follows by induction
from the two-set case (see DeVos~\cite{DeVos}), since every period
of a partial sumset is a period of the entire sumset.

\begin{lemma}\label{lem:kneser}
Let $G$ be a finite abelian group, let $t\in\N$ and let $X_1,\ldots,X_t$ be nonempty
subsets of $G$. If $\Stab(X_1+\cdots+X_t)=\{0\}$, then $	|X_1+\cdots+X_t|\ge\sum_{i=1}^t|X_i|-t+1$.
\end{lemma}

\begin{lemma}\label{lem:order}
Let $n,k\ge2$ be integers with $k\nmid n$ and let $S\in\F(C_n)$.
Suppose that $k\mid |T|$ for every zero-sum subsequence $T$ of $S$.
Then $\va{g}{S}<\ord(g)$ for every $g\in C_n$. In particular,
$0\notin\supp(S)$.
\end{lemma}
\begin{proof}
If $\va{g}{S}\ge\ord(g)$ for some $g\in C_n$, then
$g^{\ord(g)}$ is a zero-sum subsequence of $S$. Thus
$k\mid\ord(g)$ and so $k\mid n$ as $\ord(g)\mid n$, a contradiction.
\end{proof}

\begin{lemma}\label{lem:subgroup}
Let $n\ge2$ and $k\ge3$ be integers with $k\nmid n$. Let $H$ be a
subgroup of $C_n$ and $S\in\F(C_n)$. If $k\mid |T|$ for every
zero-sum subsequence $T$ of $S$, then
\[
\sum_{g\in H}\va{g}{S}\le\floor*{\frac32(|H|-1)}.
\]
\end{lemma}
\begin{proof}
Let $h=|H|$ and $S_H=\prod_{g\in H}g^{\va{g}{S}}$.
If $h=1$, then $|S_H|=0$ by Lemma~\ref{lem:order}.
If $h\ge2$, then $k\nmid h$ since $h\mid n$. It follows from
$H\cong C_h$ and Lemma~\ref{lem:known} that
\[
\sum_{g\in H}\va{g}{S}=|S_H|\le\E_k(C_h)-1
\le\floor*{\frac32(h-1)}.\qedhere
\]
\end{proof}

For integers $n,k\ge2$, put
\[
d=\prod_{p\mid\gcd(n,k)}p^{v_p(n)}.
\]
The product runs over all prime divisors of $\gcd(n,k)$, and an empty
product is equal to $1$. Thus $n/d$ is the largest divisor of $n$
relatively prime to $k$. The next lemma applies, in particular,
whenever $\gcd(n,k)=1$.

\begin{lemma}\label{prop:lift}
Let $n\ge3$ and $k\ge2$ be integers with $k\nmid n$. Set
$d=\prod_{p\mid\gcd(n,k)}p^{v_p(n)}$. If $d<k$, then
\[
\E_k(C_n)=n+\floor*{\frac{n-1}{k-1}}.
\]
\end{lemma}
\begin{proof}
Let
\[
m=\frac nd,\quad
n-1=(k-1)q+r,\quad r\in[0,k-2].
\]
Then
\begin{equation}\label{gcdmk}
\gcd(m,k)=1.
\end{equation}
Since $d\le k-1$, we have
\[
(k-1)q\le n-1=dm-1<(k-1)m,\quad
kq<n+q=kq+r+1<k(q+1).
\]
Thus $q\le m-1$ and $\lfloor(n+q)/k\rfloor=q$.

Suppose that there exists a sequence
$S=a_1\cdot\ldots\cdot a_{n+q}\in\F(C_n)$ such that $k\mid |T|$
for every zero-sum subsequence $T$ of $S$. Let $C_m=\langle e\rangle$
and let
\[
S'=(e,a_1)\cdot\ldots\cdot(e,a_{n+q})\cdot(ke,0)^{m-1-q}
\in\F(C_m\oplus C_n).
\]
Since $m\mid n$, Lemma~\ref{lem:davenport} gives
\[
|S'|=(n+q)+(m-1-q)=n+m-1=\mathsf{D}(C_n\oplus C_m).
\]
Let $U$ be a nonempty zero-sum subsequence of $S'$. Write
\begin{equation}\label{jmq}
U=\prod_{i\in I}(e,a_i)\cdot(ke,0)^j,\quad
I\subseteq[1,n+q],\quad j\in[0,m-1-q].
\end{equation}
Let $T=\prod_{i\in I}a_i$. Then
\[
\sigma(T)=0,\quad |T|+kj\equiv0\pmod m,\quad |T|+j>0.
\]
By assumption, $|T|=kt$ with $t\in[0,q]$. By \eqref{gcdmk} and \eqref{jmq}, we have
\[
m\mid t+j,\quad 1\le t+j\le q+(m-1-q)=m-1,
\]
a contradiction. Thus $\E_k(C_n)\le n+q$. The reverse inequality
follows from Lemma~\ref{lem:lower}.
\end{proof}

\section{Multiplicities and pairs of distinct terms}\label{sec:elementary}
In this section, we prove three lemmas on multiplicities and pairs of distinct terms.
\begin{lemma}\label{lem:doubles}
Let $n\ge3$ and $k\ge2$ be integers with $k\nmid n$. Let
$S\in\F(C_n)$ with $|S|\ge n$. If $k\mid |T|$ for every zero-sum
subsequence $T$ of $S$, then there exist $x,y\in\supp(S)$ such
that $2x\ne2y$.
\end{lemma}
\begin{proof}
By Lemma~\ref{lem:order}, $\height{S}\le n-1<|S|$. Let $x,y\in\supp(S)$
with $x\ne y$.

Assume to the contrary that $2g=2x$ for all
$g\in\supp(S)$. Then $\ord(x-y)=2$ and $2\mid n$.
Since $|S(xy)^{-1}|\ge n-2\ge n/2-1$, there exists
$U\mid S(xy)^{-1}$ with $|U|=n/2-1$. Then $\sigma(Ux)\ne\sigma(Uy)$ and
\[2\sigma(Ux)=2\sigma(Uy)=2(|U|+1)x=nx=0.\]
Since $\{g\in C_n\mid 2g=0\}=\{0,x-y\}$, one of $Ux$ and $Uy$ is
a zero-sum subsequence of $S$. Thus $k\mid n/2$, a contradiction.
\end{proof}

\begin{lemma}\label{lem:high-multiplicity}
Let $n\ge3$ and $k\ge6$ be integers with $k\nmid n$. Let
$q=\lfloor(n-1)/(k-1)\rfloor\ge2$ and $S\in\F(C_n)$ with $|S|=n+q$.
If $k\mid |T|$ for every zero-sum subsequence $T$ of $S$, then
\[
\height{S}\le\ceil*{\frac{2n}{3}}-2\le\frac{2n-4}{3}.
\]
\end{lemma}
\begin{proof}
Let $h=\height{S}$.
Assume to the contrary that $\va{g}{S}=h\ge\lceil2n/3\rceil-1$
for some $g\in C_n$. It follows from Lemma~\ref{lem:order} and $n\ge(k-1)q+1\ge11$ that $\ord(g)>h\ge n/2$. Thus $\ord(g)=n$.

Let $t=n-h$. Then
$1\le t\le(n+3)/3$. Since $0\notin\supp(S)$, we can write
\[
S=g^h\cdot\prod_{i=1}^{u}(b_i g)\cdot\prod_{j=1}^{v}(-w_jg),\]
where
$ b_i\in[2,t-1]$, $w_j\in[1,h]$ and $u+v=t+q$.

For each $j\in[1,v]$, the sequence $g^{w_j}\cdot(-w_jg)$ divides $S$
and has sum zero. Hence
\begin{equation}\label{wj1}
w_j+1\equiv0\pmod k,\qquad w_j\ge k-1.
\end{equation}
If $\sum_{j=1}^v w_j\ge n$, let $s$ be the least positive integer
with $\sum_{j=1}^s w_j\ge n$. Then
\[
0\le a=\sum_{j=1}^{s}w_j-n<w_s\le h.
\]
Thus $T=g^a\cdot\prod_{j=1}^s(-w_jg)$ is a zero-sum subsequence of $S$. By assumption and \eqref{wj1}, we have
\[
0\equiv |T|=a+s=\sum_{j=1}^{s}(w_j+1)-n\equiv-n\pmod k,
\]
a contradiction. Thus $(k-1)v\le\sum_{j=1}^v w_j\le n-1$, and so
\[v\leq \frac{n-1}{k-1}<\lfloor\frac{n-1}{k-1}\rfloor+1=q+1,\quad u=t+q-v\ge t.\]
Since $u\ge t\ge1$ and $2\le b_1\le t-1$, we have $t\ge3$.

Fix $i\in[1,u]$. Since $\sum_{j\ne i}b_j\ge2(u-1)\ge t$, there exists
a subset $I\subseteq[1,u]\setminus\{i\}$ of minimal cardinality
such that $B=\sum_{j\in I}b_j\ge t$. Put $X=\prod_{j\in I}(b_jg)$.
For each $j\in I$, $B-b_j\le t-1$ and $b_j\le t-1$. Hence
\[
t\le B\le 2t-2,\qquad B+b_i\le3t-3\le n,\qquad
0\le n-B-b_i<n-B\le h.
\]
It follows that
$n-B\le n-t=h$. Thus
$T_1=g^{n-B}X$ and $T_2=g^{n-B-b_i}X\cdot(b_i g)$
are zero-sum subsequences of $S$. Hence
\[
1-b_i=|T_2|-|T_1|\equiv0\pmod k.
\]
Since $i$ is arbitrary, $b_j\equiv1\pmod k$ for every $j\in[1,u]$.
Thus $0\equiv|T_1|=n-\sum_{j\in I}b_j+|I|\equiv n\pmod k$,
yielding a contradiction.
\end{proof}

\begin{lemma}\label{lem:pairs}
Let $G$ be a finite abelian group, $S\in\F(G)$ and $b\in\N$.
If $2b\le |S|$ and $\height{S}\le |S|-b$, then there exist
$x_i,y_i\in G$ for $i\in[1,b]$ such that
\[
\prod_{i=1}^b(x_i\cdot y_i)\mid S,\qquad
x_i\ne y_i\quad\text{for every }i\in[1,b].
\]
\end{lemma}
\begin{proof}
Let $|S|=\ell$ and $S=a_{1}\cdot a_{2}\cdot \ldots\cdot a_{\ell}$.
Consider the pair $(a_{i}, a_{\ell-b+i})$ for each $i\in[1,b]$.

We claim that $a_{i}\neq a_{\ell-b+i}$ for each $i\in[1,b]$.

Otherwise, there exists $j\in[1,b]$ such that $a_{j}= a_{\ell-b+j}$. Thus $\va{a_{j}}{S}\geq \ell -b+1>\height{S}$, a contradiction.

Taking $x_{i}=a_{i}$ and $y_{i}=a_{\ell-b+i}$ for each $i\in[1,b]$
proves the assertion.
\end{proof}

\section{Subsequence sums}\label{sec:complete}

\begin{lemma}\label{lem:two-complete}
Let $n,k\ge2$ be integers with $k\nmid n$. Let $S\in\F(C_n)$.
If there exist $A_1, A_2\in\F(C_n)$ and $z\in C_n$ such that $A_1A_2z\mid S$ and $\Sigma_0(A_1)=\Sigma_0(A_2)=C_n$,
then $S$ has a zero-sum subsequence $T$ with $k\nmid |T|$.
\end{lemma}
\begin{proof}
Assume to the contrary that $k\mid |T|$ for every zero-sum subsequence
$T$ of $S$.

Since $\Sigma_0(A_1)=\Sigma_0(A_2)=C_n$, for each
$j\in[0,n]$ there exist $U_j\mid A_1$ and $V_j\mid A_2$ such that
$\sigma(U_j)=jz$ and $\sigma(V_j)=-jz$. As $nz=0$, we take
$U_0=U_n=\emptyset$. For each $j\in[1,n]$, we have
\[
\sigma(U_{j-1}zV_j)=\sigma(U_jV_j)=0.
\]
Hence $|U_{j-1}|+1+|V_j|\equiv |U_j|+|V_j|\equiv0\pmod k$ and so
\[
0=|U_n|-|U_0|=\sum_{j=1}^n\bigl(|U_j|-|U_{j-1}|\bigr)
\equiv n\pmod k,
\]
a contradiction.
\end{proof}

\begin{lemma}\label{lem:period}
Let $n\ge2$ and $k\ge3$ be integers with $k\nmid n$. Let
$W\in\F(C_n)$ with $\Sigma_0(W)\ne C_n$. Suppose that $k\mid |T|$
for every zero-sum subsequence $T$ of $W$. Let
$H=\Stab(\Sigma_0(W))$ and $h=|H|$. Then
\[
\sum_{g\in C_n\setminus H}\va{g}{W}\le\frac nh-2,\quad
|W|\le\floor*{\frac32(h-1)}+\frac nh-2.
\]
Moreover, if $h=n/2$, then $\supp(W)\subseteq 2C_n$.
\end{lemma}
\begin{proof}
Consider the natural epimorphism
\begin{equation*}
\varphi: C_n\longrightarrow C_n/H.
\end{equation*}
Let $X=\Sigma_0(W)$. Since $X+H=X$, we have
$\varphi^{-1}(\varphi(X))=X$. Hence $\varphi(X)\ne C_n/H$ as $\Sigma_0(W)\ne C_n$.
For any $\varphi(g)\in\Stab(\varphi(X))$,
\[
g+X=g+X+H=\varphi^{-1}\bigl(\varphi(g)+\varphi(X)\bigr)
=\varphi^{-1}(\varphi(X))=X.
\]
Thus $g\in H$ and $\Stab(\varphi(X))=\{\bar{0}\}$.

If $W=\emptyset$, the assertions are immediate. Otherwise, write
$W=a_1\cdot\ldots\cdot a_w$.
Thus
\[\varphi(X)=\sum_{i=1}^{w}\{0,\varphi(a_{i})\}.\]
If $a_{i}\in H$, then $\varphi(a_{i})=0$ and hence $|\{0,\varphi(a_i)\}|=1$.
By Lemma~\ref{lem:kneser},
\[
\frac nh-1\ge|\varphi(X)|
=\left|\sum_{i=1}^w\{0,\varphi(a_i)\}\right|\geq 1+\sum_{i=1}^w(|\{0,\varphi(a_i)\}|-1)=1+\sum_{g\in C_n\setminus H}\va{g}{W}.
\]
Consequently, by Lemma~\ref{lem:subgroup},
\[
|W|=\sum_{g\in H}\va{g}{W}+\sum_{g\notin H}\va{g}{W}
\le\floor*{\frac32(h-1)}+\frac nh-2.
\]
If $h=n/2$, then $\sum_{g\notin H}\va{g}{W}=0$ and $H=2C_n$.
\end{proof}

\begin{corollary}\label{cor:period}
Let $n\ge2$ and $k\ge3$ be integers with $k\nmid n$. Let
$W\in\F(C_n)$ with $\Sigma_0(W)\ne C_n$. Suppose that $k\mid |T|$ for
every zero-sum subsequence $T$ of $W$. If $|W|\ge\lceil n/2\rceil$ and
$\Stab(\Sigma_0(W))\ne\{0\}$, then $2\mid n$, $\supp(W)\subseteq 2C_n$ and $|W|\le\floor*{\frac32\left(\frac n2-1\right)}$.
In particular, if $|W|>3n/4$, then $\Stab(\Sigma_0(W))=\{0\}$.
\end{corollary}
\begin{proof}
Let $h=|\Stab(\Sigma_0(W))|$. Then $h\mid n$ and $h<n$.
If $2\le h\le n/3$, then Lemma~\ref{lem:period} gives
\[|W|\le
\frac32(h-1)+\frac nh-2.\] Hence
\[
|W|-\frac{n-1}{2}\le
\frac32(h-1)+\frac nh-2-\frac{n-1}{2}
=\frac{(h-2)(3h-n)}{2h}\le0,
\]
which contradicts $|W|\ge\lceil n/2\rceil$. Hence $h=n/2$ whenever
$h>1$ and $|W|\ge\lceil n/2\rceil$. By Lemma~\ref{lem:period}, we have $\supp(W)\subseteq 2C_n$.

If $|W|>3n/4$, the last assertion follows by another application of
Lemma~\ref{lem:period}.
\end{proof}

\begin{lemma}\label{lem:layers}
Let $n\ge2$ and $k\ge3$ be integers and let $S=AB\in\F(C_n)$.
Suppose that $k\mid |T|$ for every zero-sum subsequence $T$ of $S$.
Suppose that $\Sigma_0(A)=C_n$, $|\supp(B)|\ge2$ and $|B|=s<k$.
Then the following statements hold.
\begin{enumerate}
\item $|\Sigma_0(B)|\ge 2s$.
\item If $xyuv\mid B$ with $2x\ne2y$ and $u\ne v$, then
$|\Sigma_0(B)|\ge 2s+1$.
\end{enumerate}
\end{lemma}
\begin{proof}
(1) Let $U,V\mid B$ with $\sigma(U)=\sigma(V)$. Since
$\Sigma_0(A)=C_n$, there exists $Z\mid A$ with $\sigma(Z)=-\sigma(U)$.
Then $\sigma(UZ)=\sigma(VZ)=0$ and so $|U|\equiv |V|\pmod k$.
It follows from $0\le |U|,|V|\le s<k$ that $|U|=|V|$. Thus
\[
\Sigma^{(i)}(B)\cap\Sigma^{(j)}(B)=\emptyset
\quad\text{for all }0\le i<j\le s.
\]
Let $ab\mid B$ with $a\ne b$. For each $j\in[1,s-1]$, let
$V_j\mid B(ab)^{-1}$ with $|V_j|=j-1$. Since
$\sigma(V_ja)\ne\sigma(V_jb)$, we obtain
\[
|\Sigma_0(B)|=\sum_{j=0}^s|\Sigma^{(j)}(B)|
\ge 1+2(s-1)+1=2s.
\]

(2) Since $xyuv\mid B$, we have $s\ge4$ and
\[
\{x+u,x+v,y+u,y+v\}\subseteq\Sigma^{(2)}(B).
\]
If $|\Sigma^{(2)}(B)|=2$, then $x\ne y$ and $u\ne v$ give
$x+u=y+v$ and $x+v=y+u$. Thus $2x+u+v=2y+u+v$ yields $2x=2y$,
a contradiction. Hence $|\Sigma^{(2)}(B)|\ge3$ and, by (1),
\[
|\Sigma_0(B)|=\sum_{j=0}^s|\Sigma^{(j)}(B)|
\ge 1+2(s-2)+3+1=2s+1.\qedhere
\]
\end{proof}

\begin{lemma}\label{lem:cover}
Let $n\ge3$ and $k\ge6$ be integers with $k\nmid n$. Let
$q=\lfloor(n-1)/(k-1)\rfloor\ge2$ and $S\in\F(C_n)$ with $|S|=n+q$.
Suppose that $k\mid |T|$ for every zero-sum subsequence $T$ of $S$.
Then $\Sigma_0(W)=C_n$ for every $W\mid S$ with $|W|>3n/4$.
\end{lemma}

\begin{proof}
Let $W\mid S$ with $w=|W|>3n/4$. Assume to the contrary that $\Sigma_0(W)\ne C_n$.

By Corollary~\ref{cor:period}, $\Stab(\Sigma_0(W))=\{0\}$.
Let $W=B_1\cdot\ldots\cdot B_r\cdot a_1\cdot\ldots\cdot a_t$,
where $B_i\in\F(C_n)$ and $a_j\in C_n$. Then $a_j\ne0$ by
Lemma~\ref{lem:order}. It follows from Lemma~\ref{lem:kneser} that
\begin{equation}\label{eq:long-sum}
\begin{aligned}
n-1\ge|\Sigma_0(W)|
&=\left|\sum_{i=1}^r\Sigma_0(B_i)+\sum_{j=1}^t\{0,a_j\}\right|\\
&\ge1+t+\sum_{i=1}^r\bigl(|\Sigma_0(B_i)|-1\bigr)\\
&=1+w+\sum_{i=1}^r\bigl(|\Sigma_0(B_i)|-|B_i|-1\bigr).
\end{aligned}
\end{equation}
By Lemma~\ref{lem:high-multiplicity},
we have $w>3n/4>(2n-4)/3\ge\height{S}$. Thus
there exist $x\ne y$ with $xy\mid W$.
As $k\ge6$, none of $x,y,x+y$ is zero. Hence
$|\Sigma_0(xy)|=|\{0,x,y,x+y\}|=4$.

We first claim that $\Sigma_0(SB^{-1})=C_n$ for each
$B\mid S$ with $|B|=4$.

Indeed, taking $r=1$ and $B_1=xy$ in~\eqref{eq:long-sum}, we obtain
$n-1\ge w+2$ and hence
\begin{equation}\label{wn3}
w\le n-3.
\end{equation}
It follows from $q=\lfloor(n-1)/(k-1)\rfloor$ and $k\geq 6$ that $n\ge5q+1\ge11$. Thus
$|SB^{-1}|=n+q-4\ge n-2>3n/4$ for each
$B\mid S$ with $|B|=4$. The claim now follows from~\eqref{wn3}.

Now put $r=\lceil n/12\rceil$. Then
\[
w-\height{W}>\frac{3n}{4}-\frac{2n}{3}=\frac n{12},
\quad 4r\le\frac n3+4<\frac{3n}{4}<w.
\]
Thus $w-\height{W}\ge r$ and $2r\le w$. By Lemma~\ref{lem:pairs},
there exist $r$ pairwise disjoint pairs $x_iy_i\mid W$ with $x_i\ne y_i$.
Since $w-2r\ge2r$, we can choose $B_1\cdot\ldots\cdot B_r\mid W$
such that $x_iy_i\mid B_i$ and $|B_i|=4$
for all $i\in[1,r]$. By the claim, $\Sigma_0(SB_i^{-1})=C_n$ for
all $i\in[1,r]$. Since $4<k$, Lemma~\ref{lem:layers}(1)
gives $|\Sigma_0(B_i)|\ge8$. By~\eqref{eq:long-sum},
\[
n-1\ge 1+w+(8-4-1)r>1+\frac{3n}{4}+\frac n4=n+1,
\]
a contradiction. Thus $\Sigma_0(W)= C_n$.
\end{proof}

\section{Proof of the main theorem}\label{sec:partition}

\begin{lemma}\label{lem:partition}
Let $n\ge3$ and $k\ge6$ be integers with $k\nmid n$, and put
$q=\lfloor(n-1)/(k-1)\rfloor$. If $q\ge2$, then every sequence
$S\in\F(C_n)$ of length $n+q$ has a nonempty zero-sum subsequence
$T$ with $k\nmid |T|$.
\end{lemma}
\begin{proof}
Suppose, to the contrary, that there exists a sequence $S\in\F(C_n)$
with $|S|=n+q$ such that $k\mid |T|$ for every zero-sum subsequence
$T$ of $S$. Let
\[
N=n+q,\quad w_1=\floor*{\frac{N-1}{2}},\quad
w_2=\floor*{\frac N2},\quad
\ell=\min\left\{k-1,\ceil*{\frac N4}\right\}.
\]
Since $q\geq 2$, $(k-1)q+1\le n\le(k-1)(q+1)$ and $(k-1)(q-1)\ge q$, we have
\begin{equation}\label{5q}
13\leq 6q+1\le kq+1\le N\le(k-1)(q+1)+q\le2q(k-1).
\end{equation}
Thus
\begin{equation}\label{l4}
\ell=\min\left\{k-1,\ceil*{\frac N4}\right\}\ge\min\left\{5,4\right\}\geq 4,
\end{equation}
$w_1+w_2=N-1$ and
\begin{equation}\label{eq:lengths}
2q+2\le3q\le w_1\le w_2
\le\min\left\{q(k-1),2\ceil*{\frac N4}\right\}\le q\ell.
\end{equation}
Note that $[a,b]+[c,d]=[a+c,b+d]$. Hence, by~\eqref{eq:lengths},
\[
\begin{aligned}
w_1&\in[2q+2,q\ell]=[4,\ell]+\sum_{j=2}^{q}[2,\ell],\\
w_2&\in[2q,q\ell]=\sum_{j=1}^{q}[2,\ell].
\end{aligned}
\]
Thus there exist integers $s_{ij}$, where $i\in[1,2]$
and $j\in[1,q]$, such that
\begin{equation}\label{eq:block-sizes}
\sum_{j=1}^{q}s_{ij}=w_i,\qquad
2\le s_{ij}\le\ell,\qquad s_{11}\ge4.
\end{equation}
We first claim that there exists a subsequence $xyab\mid S$ such that
\[
2x\ne2y,\quad a\ne b,\quad
x,a\notin 2C_n\ \text{ if } 2\mid n.
\]
Indeed,
if $2\mid n$, then $|2C_n|=n/2$. By Lemma~\ref{lem:subgroup}, we have $\sum_{g\in2C_n}\va{g}{S}
\le\floor*{\frac32\left(\frac n2-1\right)}$. Note that $q\geq 2$ and $k\geq 6$ give $n\geq 2k-1\geq 11$. Thus
\begin{equation}\label{5}
\sum_{g\notin2C_n}\va{g}{S}=|S|-\sum_{g\in2C_n}\va{g}{S}
\ge N-\floor*{\frac32\left(\frac n2-1\right)}
\ge\frac n4+q+\frac32>5.
\end{equation}
Choose $x\in\supp(S)$ with $x\notin2C_n$ if $2\mid n$.
By Lemma~\ref{lem:doubles}, we have $|\{2g\mid g\in\supp(S)\}|\ge2$.
Hence there exists $y\in\supp(S)$ with $2y\ne2x$. In particular,
$x\ne y$ and $xy\mid S$. Let $R=S(xy)^{-1}$. If $2\mid n$, then it follows from \eqref{5} that
\[
\sum_{g\notin2C_n}\va{g}{R}
\ge\sum_{g\notin2C_n}\va{g}{S}-2>3>0.
\]
Choose $a\in\supp(R)$ with $a\notin2C_n$ if $2\mid n$.
By Lemma~\ref{lem:high-multiplicity},
\[
\height{R}\le\height{S}\le\frac{2n-4}{3}<N-2=|R|.
\]
Thus $\supp(R)\setminus\{a\}\ne\emptyset$. Take
$b\in\supp(R)\setminus\{a\}$. This proves the claim.

Let $F=R(ab)^{-1}$ and $r=1+2(q-1)=2q-1$. By~\eqref{5q}, we have
$n\ge5q+1$. Using $\height{F}\le\height{S}$ and
Lemma~\ref{lem:high-multiplicity}, we obtain
\[
\begin{aligned}
|F|-2r&=n-3q-2\ge2q-1>0,\\
|F|-\height{F}-r
&\ge n+q-4-\frac{2n-4}{3}-(2q-1)
=\frac{n-3q-5}{3}\ge\frac{2q-4}{3}\ge0.
\end{aligned}
\]
By Lemma~\ref{lem:pairs}, $F$ contains $r$ pairwise disjoint pairs
of distinct terms. Write
\[
F=uv\cdot\prod_{i=1}^{2}\prod_{j=2}^{q}(x_{ij}y_{ij})\cdot F',
\qquad u\ne v,\quad x_{ij}\ne y_{ij}
\quad(i\in[1,2],\ j\in[2,q]).
\]
In particular, $uv\mid S(xyab)^{-1}$, whence $xyuv\cdot ab\mid S$.
Put
\[
D_{11}=xyuv,\qquad D_{21}=ab,\qquad D_{ij}=x_{ij}y_{ij}
\quad(i\in[1,2],\ j\in[2,q]).
\]
Let $e_{ij}=s_{ij}-|D_{ij}|\ge0$ for all $i\in[1,2],\ j\in[1,q]$.
By~\eqref{eq:block-sizes}, we have
\[
\sum_{i=1}^{2}\sum_{j=1}^{q}e_{ij}
=w_1+w_2-(4q+2)=N-1-(4q+2)=|F'|-1.
\]
Hence $F'=(\prod_{i=1}^{2}\prod_{j=1}^{q}E_{ij})\cdot z$ with
$|E_{ij}|=e_{ij}$ and $z\in C_n$. Let $B_{ij}=D_{ij}E_{ij}$ and
$A_i=\prod_{j=1}^{q}B_{ij}$. Then
$S=A_1\cdot A_2\cdot z$, where for all $i\in[1,2],\ j\in[2,q]$,
\[|A_i|=w_i,\,\, |B_{ij}|=s_{ij}\le\ell<k,\,\, \text{and}\,\, |\supp(B_{ij})|\ge|\supp(D_{ij})|\ge2.\]

Note that for every $i\in[1,2]$ and $j\in[1,q]$,
\[
|SB_{ij}^{-1}|\ge N-\ell\ge N-\ceil*{\frac N4}
\ge\frac{3(n+q-1)}4>\frac{3n}4.
\]
It follows from Lemma~\ref{lem:cover} that $\Sigma_0(SB_{ij}^{-1})=C_n$.
By Lemma~\ref{lem:layers}(1) applied to $S=(SB_{ij}^{-1})B_{ij}$ and
Lemma~\ref{lem:layers}(2) applied to $B_{11}$ with $xyuv\mid B_{11}$,
$2x\ne2y$ and $u\ne v$, we obtain
\[
|\Sigma_0(B_{ij})|\ge2s_{ij}\quad(i\in[1,2],\ j\in[1,q]),
\qquad |\Sigma_0(B_{11})|\ge2s_{11}+1.
\]

Suppose that $\Sigma_0(A_i)\ne C_n$ for some $i\in[1,2]$. We have
\[
|A_i|\ge w_1\ge\floor*{\frac{n+1}{2}}=\ceil*{\frac n2}.
\]
If $\Stab(\Sigma_0(A_i))\ne\{0\}$, then $2\mid n$ and
$\supp(A_i)\subseteq2C_n$ by Corollary~\ref{cor:period}. This contradicts
$x\mid A_1$, $a\mid A_2$ and $x,a\notin2C_n$ when $2\mid n$.
Thus $\Stab(\Sigma_0(A_i))=\{0\}$. By Lemma~\ref{lem:kneser},
\[
\begin{aligned}
n-1&\ge|\Sigma_0(A_i)|
=\left|\sum_{j=1}^{q}\Sigma_0(B_{ij})\right|\\
&\ge\sum_{j=1}^{q}|\Sigma_0(B_{ij})|-q+1\\
&\ge
\begin{cases}
2w_1-q+2 & \text{if }i=1,\\
2w_2-q+1 & \text{if }i=2
\end{cases}\\
&\ge\min\{2w_1+2,2w_2+1\}-q=N-q=n,
\end{aligned}
\]
a contradiction. Hence $\Sigma_0(A_1)=\Sigma_0(A_2)=C_n$.
By Lemma~\ref{lem:two-complete}, $A_1A_2z=S$ has a zero-sum
subsequence $T$ with $k\nmid |T|$, contrary to our assumption.
\end{proof}
We now prove the main theorem.
\begin{proof}[Proof of Theorem~\ref{thm:main}]
Let $q=\lfloor(n-1)/(k-1)\rfloor$ and
$d=\prod_{p\mid\gcd(n,k)}p^{v_p(n)}$.

By Lemma~\ref{lem:lower}, we have
$\E_k(C_n)\ge n+q$.

Since $d\mid n$ and $k\nmid n$, we have $d\ne k$.
If $d<k$, the assertion follows from Lemma~\ref{prop:lift}.

Suppose that $d>k$. If $k=p^\alpha$ for some prime $p$ and
$\alpha\in\N$, then $v_p(n)<\alpha$ and $d=p^{v_p(n)}<k$, a contradiction.
Thus $k$ has at least two distinct prime divisors. In particular,
$6\le k<d\le n$ and $q\ge1$.

If $q=1$, then $n\le2k-2$ and $\lceil n/2\rceil\le k-1<k<n$.
The result follows from
Lemma~\ref{lem:known}.
If $q\ge2$, then every $S\in\F(C_n)$ with $|S|\ge n+q$ contains
a subsequence $S_0$ of length $n+q$. By Lemma~\ref{lem:partition},
there exists $T\mid S_0$ with $\sigma(T)=0$ and $k\nmid |T|$.
Hence $\E_k(C_n)\le n+q$. In either case,
\[
\E_k(C_n)=n+\floor*{\frac{n-1}{k-1}}
=\floor*{\frac{k(n-1)}{k-1}}+1.\qedhere
\]
\end{proof}
%

\bigskip
\subsection*{Acknowledgements}
This work was supported in part by the Fundamental Research Funds for the Central Universities. 

\end{document}